\documentclass[11pt]{amsart}
\usepackage[T1]{fontenc}
\usepackage[utf8]{inputenc}
\usepackage{lmodern,amssymb,mathtools,booktabs,enumitem,microtype}
\usepackage[a4paper,margin=2.7cm]{geometry}
\usepackage[hidelinks]{hyperref}
\newtheorem{theorem}{Theorem}[section]
\newtheorem{proposition}[theorem]{Proposition}
\newtheorem{corollary}[theorem]{Corollary}
\theoremstyle{definition}
\newtheorem{definition}[theorem]{Definition}
\newtheorem{assumption}[theorem]{Assumption}
\theoremstyle{remark}
\newtheorem{remark}[theorem]{Remark}
\numberwithin{equation}{section}
\newcommand{\T}{\mathcal{T}}
\newcommand{\M}{\mathcal{M}}
\newcommand{\Hh}{\mathcal{H}}
\renewcommand{\H}{\mathbb{H}}
\newcommand{\C}{\mathbb{C}}
\newcommand{\R}{\mathbb{R}}
\newcommand{\Z}{\mathbb{Z}}
\newcommand{\D}{\mathbb{D}}
\newcommand{\E}{\mathbb{E}}
\renewcommand{\P}{\mathbb{P}}
\newcommand{\dbar}{\bar\partial}
\newcommand{\ip}[2]{\langle #1,#2\rangle}
\newcommand{\norm}[1]{\lVert #1\rVert}
\newcommand{\abs}[1]{\lvert #1\rvert}
\newcommand{\intp}{\mathbin{\lrcorner}}
\newcommand{\vol}{\mathrm{vol}}
\newcommand{\SL}{\mathsf{SL}}

\title[Global moduli and Kuranishi diffusions]{Global Moduli and Kuranishi Diffusions: Re-centring,
Weil--Petersson Brownian Motion and Equivariant Lifts}
\author{Andrej Srakar}
\address{Jo\v{z}ef Stefan Institute, Ljubljana, and University of Ljubljana, Slovenia}
\email{andrej.srakar@ijs.si}

\begin{document}
\begin{abstract}
A Kuranishi chart of a compact complex manifold carries a natural K\"ahler metric, the pull-back of the $L^2$ metric on Beltrami differentials, and hence a local Brownian motion. We ask whether these local diffusions descend to a canonical diffusion on a global moduli space, equivariantly under automorphisms and mapping classes. Taken literally, the answer is negative: a single metric agreeing with the chart metric centred at every point must be the Weil--Petersson metric $G$, and on Teichm\"uller spaces and Siegel spaces the chart metrics are flat while $G$ is not. On the other hand, the generator of the chart centred at $p$, evaluated at $p$, always equals $\frac12\Delta_G$. Consequently, the procedure ``run the local Kuranishi diffusion for a short time, re-centre, repeat'' converges to Weil--Petersson Brownian motion, which is equivariant and independent of the holomorphic gauge. We prove that this diffusion is conservative, recurrent and ergodic whenever $G$ is dominated by a complete finite-volume metric, which covers moduli of curves and of polarised Calabi--Yau manifolds although $G$ may be incomplete. In Kuranishi coordinates we expand the Weil--Petersson potential to fourth order and compare it with the chart metric. For elliptic curves there is a global equivariant holomorphic isometric lift into $\ell^2$, along which Brownian motion is a conformal martingale; no invariant such lift exists, and for abelian varieties of dimension at least two and polarised K3 surfaces there is not even a local one. Finally, without a polarisation there may be no equivariant diffusion at all: for complex tori of dimension $n\ge2$ no $\SL(2n,\Z)$-invariant non-degenerate diffusion coefficient exists.
\end{abstract}
\maketitle

\medskip
\setcounter{tocdepth}{1}
\tableofcontents

\section{Introduction}
\subsection{The question}
The companion paper \cite{SrakarBM} studies Brownian motion on the regular locus of a single Kuranishi chart. If $\Phi_p$ denotes the Kuranishi map based at a compact complex manifold $X_p$, the induced metric is $g_p=\Phi_p^*\ip{\cdot}{\cdot}_{L^2}$. It depends both on the base point $p$ and on the Hermitian metric used to define the formal adjoint $\dbar^*$. An open direction of \cite[\S8, (D2)]{SrakarBM} asks in substance: on global moduli spaces, is there a canonical consistent family of Kuranishi diffusions descending from local charts? Such a construction requires equivariance under the discrete group of automorphisms and mapping classes, as well as a gauge-independent notion of ``Brownian motion of complex structures''.

The answer we obtain has three parts:
\begin{enumerate}[label=(\roman*)]
\item \textbf{No}, if ``consistent'' means that a single diffusion on moduli space restricts near each point $p$ to the Brownian motion of the local chart metric $g_p$.
\item \textbf{Yes, and essentially uniquely}, if it means that the diffusion agrees at each point $p$ with the infinitesimal generator of the chart centred at $p$. The resulting process is Weil--Petersson Brownian motion.
\item \textbf{The answer depends on a polarisation.} Without it, there need not exist any equivariant non-degenerate diffusion on the deformation space.
\end{enumerate}

\subsection{Main results}
Throughout, $\T$ is a complex manifold of marked polarised structures, $\Gamma$ a discrete group acting properly discontinuously and holomorphically on $\T$, $G$ the Weil--Petersson metric, and $\M=\Gamma\backslash\T$ the resulting moduli space or orbifold. Precise hypotheses are laid out in Section~\ref{sec:data}.

\begin{theorem}[Theorem A: no literal gluing; Section \ref{sec:glue}]
Suppose a Riemannian metric $g$ on an open set $U\subset\T$ agrees with $g_p$ on a neighbourhood of every $p\in U$. Then $g=G$ on $U$ and $g_p=G$ near each $p$. No such $g$ exists for moduli of compact Riemann surfaces of genus $\ge1$, for principally polarised abelian varieties, or for polarised K3 surfaces. Moreover, for principally polarised abelian varieties of dimension $\ge2$ and polarised K3 surfaces, $G$ is not induced by any local holomorphic isometric immersion into a Hilbert space.
\end{theorem}
\begin{theorem}[Theorem B: re-centring; Section \ref{sec:recentre}]
For every $p\in\T$ and every $f\in C^2$ near $p$ one has $\frac12\Delta_{g_p}f(p)=\frac12\Delta_Gf(p)$. The Markov chains obtained by running the Kuranishi Brownian motion of the chart centred at the current position for a short time $\varepsilon>0$, and then re-centring (with chart radii as in Section~\ref{sec:chains}), converge in law as $\varepsilon\downarrow0$ to $G$-Brownian motion whenever the latter is non-explosive. In normal Kuranishi coordinates, the two diffusions started at $p$ and stopped on leaving a small ball can be coupled with mean-square error $O(t^3)$.
\end{theorem}
\begin{theorem}[Theorem C: global theory; Section \ref{sec:global}]
Let $M$ be a connected K\"ahler manifold (or orbifold) whose K\"ahler form satisfies $\omega\le C\omega_P$ for a complete Hermitian metric $\omega_P$ of finite volume. Then $M$ has finite $\omega$-volume, Brownian motion on $M$ is conservative and recurrent, and the normalised volume measure $\pi=\vol_\omega/\vol_\omega(M)$ is its unique invariant probability. The hypothesis holds for moduli of curves (recovering the stochastic completeness proved in \cite{BMMW}) and for moduli of polarised Calabi--Yau manifolds with level structure.
\end{theorem}
\begin{theorem}[Theorem D: Weil--Petersson potential in Kuranishi gauge; Section \ref{sec:wp}]
For polarised Calabi--Yau manifolds, with $\alpha_2^0=\frac12(a\wedge a)\intp\Omega$ and $\Hh$ the harmonic projection, the Calabi diastasis of $G$ at $p$ is
\[D_G(a)=\norm a^2+\tfrac12\norm a^4-\norm{\Hh\alpha_2^0}^2+O(\abs a^5),\]
while that of $g_p$ is
\[D_{g_p}(a)=\norm a^2+\norm{(1-\Hh)\alpha_2^0}^2+O(\abs a^5).\]
In particular, Kuranishi coordinates are normal for $G$ at the origin.
\end{theorem}
\begin{theorem}[Theorem E: equivariant and invariant lifts; Section \ref{sec:lifts}]
For elliptic curves, the map $\Psi(a)=(a^n/\sqrt n)_{n\ge1}$ is a holomorphic isometric immersion of $(\H,G)$ into $\ell^2$, equivariant under an affine isometric action of $\SL(2,\R)$. Along it, $G$-Brownian motion is a conformal martingale with $\E\norm{\Psi(B_t)}^2=2t$. Under the hypothesis of Theorem C, with $\dim\T\ge1$, no holomorphic isometric immersion of $\T$ into a Hilbert space is invariant under a finite-index subgroup of $\Gamma$.
\end{theorem}
\begin{theorem}[Theorem F: necessity of a polarisation; Section \ref{sec:unpol}]
For $n\ge2$ there is no $\SL(2n,\Z)$-invariant measurable field of positive definite diffusion coefficients on the space of orientation-compatible complex structures on the real torus $\R^{2n}/\Z^{2n}$.
\end{theorem}

\subsection{Relation to the literature}
The Weil--Petersson metric on Calabi--Yau moduli and its flat (Tian--Todorov, or BCOV) coordinates are classical \cite{Tian,Todorov,BCOV}, including the normality of these coordinates for $G$; the fourth-order term in Theorem D is a form of Strominger's special geometry curvature formula \cite{Strominger}. The metric is in general incomplete \cite{Wolpert75,Wang} and has finite volume \cite{LuSunVol}. Stochastic completeness of the Weil--Petersson metric on moduli of curves was proved in \cite{BMMW} using capacity estimates \cite{Masamune,GrigMas}; essential self-adjointness and discreteness of the spectrum there are due to Ji, Mazzeo, M\"uller and Vasy \cite{JMMV}. Obstructions to K\"ahler immersions go back to Calabi \cite{Calabi} and are studied for homogeneous and symmetric spaces in \cite{DiScalaLoi,DIL}.

What we add in the present work is the direct connection between these classical geometric and analytic facts and the theory of Kuranishi diffusions: the gluing obstruction, the re-centring convergence theorem, a short unified proof of conservativity and ergodicity by metric domination, and the analysis of global lifts and unpolarised tori. We do not claim novelty for the classical ingredients.

\subsection{Conventions}
In holomorphic coordinates $(z^1,\dots,z^m)$ a Hermitian metric is written $g=\sum_{k,l}G_{k\bar l}\,dz^kd\bar z^l$, with associated $(1,1)$-form $\omega=\frac i2\sum_{k,l}G_{k\bar l}\,dz^k\wedge d\bar z^l$, normalised so that $G=I$ is the Euclidean metric on $\C^m=\R^{2m}$. For a K\"ahler metric,
\[\Delta_gf=4\sum_{k,l=1}^mG^{\bar lk}\partial_k\partial_{\bar l}f,\]
where $(G^{\bar lk})$ is the inverse of $(G_{k\bar l})$. Brownian motion of $g$ has generator $\frac12\Delta_g$. All manifolds are connected unless otherwise stated.

\section{Global moduli data and centred Kuranishi charts}\label{sec:data}
\subsection{The data}
\begin{assumption}\label{ass:data}
We are given the following global moduli data.
\begin{enumerate}[label=(M\arabic*)]
\item A complex manifold $\T$ of dimension $m$ and a holomorphic family $\pi:\mathcal X\to\T$ of compact K\"ahler manifolds $X_p=\pi^{-1}(p)$ with polarisation classes, whose Kodaira--Spencer map identifies $T_p\T$ with the polarised part $\Hh_p\subset H^1(X_p,T^{1,0}X_p)$. All these deformations are unobstructed.
\item A discrete group $\Gamma$ acting properly discontinuously and holomorphically on $\T$, such that each $\gamma\in\Gamma$ is covered by a biholomorphism of $\mathcal X$ restricting to maps $f_\gamma:X_p\to X_{\gamma p}$ that preserve the polarisations.
\item A smooth family of canonical K\"ahler metrics $h_p$ on $X_p$ of unit volume such that every $f_\gamma$ is an isometry. We identify $\Hh_p$ with the $h_p$-harmonic representatives and assume that the Weil--Petersson metric $G_p(u,u)=\norm u^2_{L^2(h_p)}$ is K\"ahler (cf.\ \cite{Koiso,FujikiSchumacher}).
\item The chart maps $\chi_p$ of Definition~\ref{def:chart} depend smoothly on $(p,a)$ after a local smooth unitary trivialisation of $\Hh$, and have radii bounded below by a positive continuous $\Gamma$-invariant function $r(p)$.
\end{enumerate}
\end{assumption}
The motivating examples are the following. Assumption~\ref{ass:data} is a hypothesis: we do not verify (M1)--(M4) in general for these classes (for instance, walls must be removed for polarised K3 surfaces).
\begin{itemize}
\item compact Riemann surfaces of genus $\ge1$ with constant curvature metrics ($\T$ is Teichm\"uller space, $\Gamma$ the mapping class group);
\item polarised abelian varieties (Siegel space $\H_g$, with $\mathsf{Sp}(2g,\Z)$ in the principally polarised case);
\item polarised Calabi--Yau or hyperk\"ahler manifolds with Ricci-flat metrics \cite{Yau}, on a cover of the moduli space carrying a universal family \cite{Viehweg}, subject to the existence of the cover described in (M1)--(M2);
\item canonically polarised manifolds with K\"ahler--Einstein metrics when deformations are unobstructed \cite{Yau,FujikiSchumacher}.
\end{itemize}
The global existence of the pair $(\T,\Gamma)$ is a hypothesis, not something we construct here.

\subsection{Centred charts}
For $p\in\T$ let $\dbar_p^*$ and $\mathsf G_p$ be the formal adjoint and Green operator for $h_p$, and set $T_p=\dbar_p^*\mathsf G_p$. For small $a\in\Hh_p$ let $\Phi_p(a)\in A^{0,1}(X_p,T^{1,0}X_p)$ be the unique small Kuranishi solution \cite{Kuranishi,Kodaira} of
\begin{equation}\label{eq:kur}
\Phi_p(a)=a-\tfrac12T_p[\Phi_p(a),\Phi_p(a)].
\end{equation}
The map $\Phi_p$ is holomorphic in $a$, satisfies $\dbar_p\Phi_p(a)+\frac12[\Phi_p(a),\Phi_p(a)]=0$ by unobstructedness, and $\Phi_p(a)-a\perp\Hh_p$ in $L^2(h_p)$.
\begin{definition}\label{def:chart}
The \emph{Kuranishi chart centred at $p$} is the classifying map $\chi_p:B_{r(p)}\subset\Hh_p\to\T$ of the family of complex structures defined by $\Phi_p(a)$. It is holomorphic, $\chi_p(0)=p$, and $d\chi_p(0)$ is the Kodaira--Spencer identification. We take $r(p)$ so small that $\chi_p$ is a biholomorphism onto its image. The \emph{Kuranishi metric centred at $p$} is $g_p=(\chi_p^{-1})^*\Phi_p^*\ip{\cdot}{\cdot}_{L^2(h_p)}$ on $\chi_p(B_{r(p)})$.
\end{definition}
Being the pull-back of a flat $L^2$ metric by a holomorphic immersion, $g_p$ is K\"ahler (cf.\ \cite[\S2]{SrakarBM}), and in the centred coordinates $g_p(a)=I+O(\abs a^2)$. In the same coordinates $G(0)=I$. Consequently
\begin{equation}\label{eq:centre}
g_p(p)=G(p)\qquad\text{for every }p\in\T.
\end{equation}

\subsection{Naturality and equivariance}
\begin{proposition}[Equivariance]\label{prop:equiv}
For any $\gamma\in\Gamma$ with isometric lift $f=f_\gamma:X_p\to X_{\gamma p}$,
\[\Phi_{\gamma p}(f_*a)=f_*\Phi_p(a),\quad\chi_{\gamma p}(f_*a)=\gamma\chi_p(a),\quad\gamma^*g_{\gamma p}=g_p,\quad\gamma^*G=G.\]
\end{proposition}
\begin{proof}
Since $f$ is an isometric biholomorphism $(X_p,h_p)\to(X_{\gamma p},h_{\gamma p})$, $f_*$ commutes with $\dbar$, $\dbar^*$, the Green operator and the Fr\"olicher--Nijenhuis bracket, maps harmonic forms isometrically onto harmonic forms and preserves the $L^2$ product. Applying $f_*$ to \eqref{eq:kur} shows that $f_*\Phi_p(a)$ solves the Kuranishi equation at $\gamma p$ with parameter $f_*a$; uniqueness gives the first identity. The structure given by $f_*\Phi_p(a)$ is isomorphic via $f$ to that given by $\Phi_p(a)$, and by (M2) this isomorphism is compatible with the action of $\gamma$ on the family; hence $\chi_{\gamma p}(f_*a)=\gamma\chi_p(a)$. The metric identities follow.
\end{proof}
In particular, for $\gamma$ in the finite stabiliser of $p$, $\chi_p$ intertwines a unitary linear action on $\Hh_p$ with the action of $\gamma$ on $\T$. The centred charts therefore serve as orbifold charts for $\M$, and constructions natural in $(X_p,h_p)$ descend to $\M$.

\section{Weil--Petersson geometry in Kuranishi coordinates}\label{sec:wp}
Let $X$ be a polarised Calabi--Yau or hyperk\"ahler manifold of complex dimension $n$ with its Ricci-flat K\"ahler metric $h$ of unit volume, and let $a\in\Hh$ be a polarised harmonic Beltrami differential ($a\intp\omega_h=0$). Choose a holomorphic $n$-form $\Omega$ with $\abs\Omega_h\equiv1$. The Hodge--Riemann relations read
\begin{equation}\label{eq:HR}
i^{n^2}\int_X\beta\wedge\bar\beta=(-1)^q\norm\beta^2
\end{equation}
for every primitive $n$-form $\beta$ of bidegree $(n-q,q)$. Set $\phi=\Phi_p(a)$ and
\[\Omega_a=e^\phi\intp\Omega=\sum_{k=0}^n\alpha_k(a),\qquad\alpha_k=\tfrac1{k!}\,\phi^{\wedge k}\intp\Omega\in A^{n-k,k}(X).\]
By the Tian--Todorov construction \cite{Tian,Todorov}, $\phi\intp\Omega-a\intp\Omega$ is $\dbar^*$-exact and $\Omega_a$ is a $d$-closed holomorphic $n$-form on the deformed manifold $X_a$, depending holomorphically on $a$; the gauge-fixed Tian--Todorov equation coincides with \eqref{eq:kur}, whose small solution is unique. Moreover, the condition $\phi\intp\omega_h=0$ is preserved by the bracket and by $T_p$, so uniqueness gives $\phi\intp\omega_h=0$. Consequently $\Omega_a\wedge\omega_h=e^\phi\intp(\Omega\wedge\omega_h)=0$, and every $\alpha_k$ is primitive. The Weil--Petersson potential is $-\log N(a)$, where $N(a)=i^{n^2}\int_X\Omega_a\wedge\overline{\Omega_a}$.

\begin{theorem}\label{thm:wp}
The function $D_G(a)=-\log N(a)$ is the Calabi diastasis of $G$ at $p$, and
\begin{equation}\label{eq:DG}
D_G(a)=\norm a^2+\tfrac12\norm a^4-\norm{\Hh\alpha_2^0}^2+O(\abs a^5),
\end{equation}
while the diastasis of $g_p$ satisfies
\begin{equation}\label{eq:Dg}
D_{g_p}(a)=\norm{\Phi_p(a)}^2=\norm a^2+\norm{(1-\Hh)\alpha_2^0}^2+O(\abs a^5),
\end{equation}
where $\alpha_2^0=\frac12(a\wedge a)\intp\Omega$. Consequently $G_{k\bar l}(a)=\delta_{kl}+O(\abs a^2)$: Kuranishi coordinates are normal for $G$ at the origin.
\end{theorem}
\begin{proof}
\emph{Step 1.} Polarising gives $N(a,\bar b)=i^{n^2}\int_X\Omega_a\wedge\overline{\Omega_b}$. By bidegree, only the $(n,0)$-part of $\Omega_a$ pairs with $\bar\Omega$, and it equals $\Omega$. Hence $N(a,0)=N(0,\bar b)=1$, so $-\log N(a,\bar a)$ has no purely holomorphic or anti-holomorphic terms: it is the Calabi diastasis \cite{Calabi}. Similarly $\norm{\Phi_p(a)}^2$ is the diastasis of $g_p$.

\emph{Step 2.} By bidegree, $\alpha_j\wedge\bar\alpha_k$ has type $(n,n)$ only when $j=k$. The term $k=0$ equals $1$. Write $\alpha_1=\eta_0+\eta$ with $\eta_0=a\intp\Omega$ harmonic and $\eta=(\phi-a)\intp\Omega$. Contraction with the parallel form $\Omega$ is a pointwise isometry commuting with $\dbar$ and $\dbar^*$, so $\eta\in\operatorname{im}\dbar^*$ is orthogonal to $\eta_0$; both are primitive. By \eqref{eq:HR} the $k=1$ term is $-\norm a^2-\norm\eta^2$, the $k=2$ term is $\norm{\alpha_2}^2$, and the terms with $k\ge3$ are $O(\abs a^6)$. With $\phi=a+\phi_2+O(\abs a^3)$, $\phi_2=-\frac12T[a,a]$ and $\eta_2=\phi_2\intp\Omega$,
\begin{equation}\label{eq:N}
N(a)=1-\norm a^2-\norm{\eta_2}^2+\norm{\alpha_2^0}^2+O(\abs a^5).
\end{equation}

\emph{Step 3: $\norm{\eta_2}=\norm{(1-\Hh)\alpha_2^0}$.} The $(n-1,2)$-component of $d\Omega_a=0$ is $\dbar\alpha_1+\partial\alpha_2=0$, with quadratic part $\dbar\eta_2=-\partial\alpha_2^0$. The $(n-2,3)$-component is $\dbar\alpha_2+\partial\alpha_3=0$; as $\alpha_3$ is at least cubic, $\dbar\alpha_2^0=0$. Since $\alpha_2^0$ is primitive, the identity $\partial^*=i[\Lambda,\dbar]$ gives $\partial^*\alpha_2^0=0$. Using $\eta_2\in\operatorname{im}\dbar^*$ and $\Delta_\partial=\Delta_{\dbar}$,
\[\norm{\eta_2}^2=\ip{\mathsf G\dbar\eta_2}{\dbar\eta_2}=\ip{\mathsf G\partial\alpha_2^0}{\partial\alpha_2^0}=\ip{\mathsf G\partial^*\partial\alpha_2^0}{\alpha_2^0}=\ip{(1-\Hh)\alpha_2^0}{\alpha_2^0}.\]

\emph{Step 4.} Substituting into \eqref{eq:N} gives $N(a)=1-\norm a^2+\norm{\Hh\alpha_2^0}^2+O(\abs a^5)$, and $-\log(1-u)=u+\frac12u^2+O(u^3)$ gives \eqref{eq:DG}. Equation \eqref{eq:Dg} follows from $\Phi_p(a)-a\perp\Hh$ and $\norm{\phi_2}=\norm{\eta_2}$. The absence of cubic terms in \eqref{eq:DG} implies $\partial G(0)=0$.
\end{proof}
\begin{corollary}\label{cor:diff}
One has $D_G(a)-D_{g_p}(a)=\frac12\norm a^4-\norm{\alpha_2^0}^2+O(\abs a^5)$. Hence, if $g_p=G$ near $p$, then $\norm{\frac12(a\wedge a)\intp\Omega}^2=\frac12\norm a^4$ for all $a\in\Hh$.
\end{corollary}
\begin{corollary}\label{cor:theta}
Let $\Theta=d\vol_{g_p}/d\vol_G$ be the volume density of the chart metric relative to the Weil--Petersson metric. Then $\Theta(a)=1+O(\abs a^2)$.
\end{corollary}
\begin{proof}
In the coordinates $a$ both metric matrices are $I+O(\abs a^2)$.
\end{proof}
\begin{remark}
In particular, for polarised deformations the trace condition $d\log\det G(0)=0$ always holds. This is a direct consequence of the normality of flat coordinates \cite{Tian,Todorov,BCOV}.
\end{remark}
\begin{remark}
For polarised K3 surfaces $\alpha_2^0=f\bar\Omega$ for a smooth function $f$, and $\Hh\alpha_2^0=(\int_Xf)\bar\Omega$ is computed by the intersection form. Thus \eqref{eq:DG} reproduces the fourth-order Taylor polynomial of the type IV period-domain potential (compare the proof of Theorem~\ref{thm:noimm}), a check on signs and constants.
\end{remark}

\section{Why local Kuranishi diffusions do not glue}\label{sec:glue}
\begin{theorem}\label{thm:glue}
Let $U\subset\T$ be open and $L$ a second-order diffusion operator on $U$ such that for every $p\in U$ one has $L=\frac12\Delta_{g_p}$ on some neighbourhood of $p$. Then $L=\frac12\Delta_G$ and $g_p=G$ near each $p\in U$. In particular, $G$ then admits near every point a holomorphic isometric immersion $\Phi_p$ into a Hilbert space.
\end{theorem}
\begin{proof}
The principal symbol of $L$ defines a smooth Riemannian metric $g$ on $U$ with $g=g_p$ near each $p$. By \eqref{eq:centre}, $g(p)=g_p(p)=G(p)$. Hence $g=G$ on $U$ and $g_p=G$ near every $p$, so $L=\frac12\Delta_{g_p}=\frac12\Delta_G$ there.
\end{proof}
One may weaken consistency to equality up to a random change of time; this only rescues complex dimension one.
\begin{proposition}[Time changes]
Let $p\in\T$.
\begin{enumerate}[label=(\alph*)]
\item If $m=1$, write $g_p=\lambda_pG$ near $p$. The Brownian motion $A$ of $g_p$, up to its exit from a small disc, is $G$-Brownian motion run with the clock $\theta_t=\int_0^t\lambda_p(A_s)^{-1}ds$.
\item If $m\ge2$ and the Brownian motion of $g_p$ is a time change of $G$-Brownian motion near $p$ with a $C^1$ speed, then $g_p=G$ near $p$.
\end{enumerate}
\end{proposition}
\begin{proof}
(a) Hermitian metrics on a Riemann surface are conformal, and $\Delta_{\lambda G}=\lambda^{-1}\Delta_G$; hence $A_t=B_{\theta_t}$ in law for a $G$-Brownian motion $B$. (b) Comparing principal symbols gives $g_p=\lambda G$ with $\lambda>0$ of class $C^1$. Both K\"ahler forms are closed, so $0=d(\lambda\omega_G)=d\lambda\wedge\omega_G$. For $m\ge2$ the Lefschetz map on $1$-forms is injective, so $d\lambda=0$. By \eqref{eq:centre}, $\lambda=\lambda(p)=1$.
\end{proof}
\begin{theorem}\label{thm:flat}
For compact Riemann surfaces of genus $\ge1$ and for polarised abelian varieties, $g_p$ is flat while $G$ is not; hence $g_p\ne G$ on every neighbourhood of $p$.
\end{theorem}
\begin{proof}
For curves $(0,2)$-forms vanish, so $[\phi,\phi]=0$ and $\Phi_p(a)=a$. For abelian varieties the harmonic representatives of the flat metric have constant coefficients, their brackets vanish, and again $\Phi_p(a)=a$. Thus $g_p$ is flat. On the other hand, the Weil--Petersson metric of Teichm\"uller space has negative holomorphic sectional curvature \cite{Ahlfors61,Wolpert86} (in genus one it is the hyperbolic metric), and that of Siegel space is the non-flat symmetric metric.
\end{proof}
\begin{theorem}\label{thm:noimm}
The Weil--Petersson metric of principally polarised abelian varieties of dimension $g\ge2$, and of polarised K3 surfaces (moduli dimension $19$), admits no holomorphic isometric immersion of any open set into a complex Hilbert space. Consequently, for polarised K3 surfaces $g_p\ne G$ on every neighbourhood of $p$.
\end{theorem}
\begin{proof}
The metrics in question are homogeneous, so it suffices to work at the origin of the period domain. By Calabi's criterion \cite{Calabi}, if $f$ is such an immersion with $f(0)=0$, then the diastasis is $\norm{f(z)}^2$, so its coefficient matrix $(b_{IJ})$ in $D(z)=\sum b_{IJ}z^I\bar z^J$ is positive semi-definite. We find a negative direction in bidegree $(2,2)$.

\emph{Abelian varieties.} Up to a positive constant, $D(Z)=-\log\det(I-Z\bar Z)=\sum_{k\ge1}\frac1k\operatorname{tr}(Z\bar Z)^k$ with $Z$ symmetric. It suffices to take $g=2$, restricting to a totally geodesic copy of $\H_2$ for larger $g$. With $Z=\begin{psmallmatrix}z_1&z_2\\z_2&z_3\end{psmallmatrix}$, the $(2,2)$-part is
\[\tfrac12\operatorname{tr}(Z\bar Z)^2=\tfrac12\big(\abs{z_1}^2+2\abs{z_2}^2+\abs{z_3}^2\big)^2-\abs{z_1z_3-z_2^2}^2.\]
On the span of the monomials $z_1z_3$ and $z_2^2$ its coefficient matrix is $\begin{psmallmatrix}0&1\\1&1\end{psmallmatrix}$, which has determinant $-1$ and is therefore indefinite.

\emph{K3 surfaces.} The period domain is of type IV. Choose isotropic vectors $u,\bar u$ with $(u,\bar u)=1$ spanning the complexification of a positive plane, and a basis $e_1,\dots,e_N$ ($N=19$) of its orthogonal complement with $(e_i,e_j)=-\delta_{ij}$. The vector $\Omega_z=u+\sum_iz_ie_i+\frac12(\sum_iz_i^2)\bar u$ is isotropic and $(\Omega_z,\bar\Omega_z)=1-\abs z^2+\frac14\abs{\sum_iz_i^2}^2$. Hence $D(z)=-\log(\Omega_z,\bar\Omega_z)$ has $(2,2)$-part $\frac12\abs z^4-\frac14\abs{\sum_iz_i^2}^2$. On the span of $z_1^2,\dots,z_N^2$ the matrix is $\frac12I-\frac14J$, with $J$ the all-ones matrix; its eigenvalue on $(1,\dots,1)$ is $\frac12-\frac N4<0$. Rescaling $G$ by a positive constant rescales $D$, so the conclusion does not depend on normalisations. The last assertion follows because $\Phi_p$ is a holomorphic isometric immersion of $g_p$.
\end{proof}

\section{The canonical diffusion: re-centring}\label{sec:recentre}
\subsection{The centred generator}
\begin{theorem}\label{thm:centred}
For every $p\in\T$ and $f\in C^2$ near $p$, $\frac12\Delta_{g_p}f(p)=\frac12\Delta_Gf(p)$. Hence $L^cf(p):=\frac12\Delta_{g_p}f(p)$ is the Weil--Petersson half-Laplacian, a $\Gamma$-equivariant operator.
\end{theorem}
\begin{proof}
For a K\"ahler metric, $\Delta f(p)=4G^{\bar lk}(p)\partial_k\partial_{\bar l}f(p)$ depends on the metric only through its value at $p$. Apply \eqref{eq:centre}.
\end{proof}
The statement is elementary, but its conceptual content is sharp: the dependence of $g_p$ on the gauge away from the centre is invisible to a diffusion that is re-centred continuously.

\subsection{Other metrics on the fibres and non-holomorphic gauges}
\begin{proposition}
Let $h'_p$ be a smooth $\Gamma$-equivariant family of Hermitian metrics on the fibres, $A_p(u,u)$ the squared $L^2(h'_p)$-norm of the $h'_p$-harmonic representative of $u$, and $g'_p$ the corresponding centred Kuranishi metrics. Then $\frac12\Delta_{g'_p}f(p)=2A^{\bar lk}(p)\partial_k\partial_{\bar l}f(p)$, the Chern half-Laplacian of the Hermitian metric $A$ on $\T$.
\end{proposition}
\begin{proof}
$g'_p$ is K\"ahler (a holomorphic pull-back of a flat metric) and $g'_p(p)=A(p)$.
\end{proof}
The Chern Laplacian coincides with the Laplace--Beltrami operator of $A$ precisely when $A$ is balanced \cite{Gauduchon}; in general they differ by a first-order torsion term.
\begin{proposition}\label{prop:gauge}
Let $\chi_p:(T_p\T,0)\to(\T,p)$ be a smooth family of maps with $d\chi_p(0)=\mathrm{id}$. Then
\[\tfrac12\Delta_{\mathrm{flat}}(f\circ\chi_p)(0)=\tfrac12\Delta_Gf(p)+df_p(b_p),\qquad b_p=\tfrac12\sum_{\alpha=1}^{2m}(\nabla d\chi_p)(0)(e_\alpha,e_\alpha),\]
for a $G$-orthonormal real basis $(e_\alpha)$. If $\chi_p$ is holomorphic then $b_p=0$.
\end{proposition}
\begin{proof}
By the chain rule, $\mathrm{Hess}(f\circ\chi)(e,e)=\mathrm{Hess}_Gf(d\chi e,d\chi e)+df(\nabla d\chi(e,e))$; take the trace. A holomorphic map between K\"ahler manifolds is harmonic, so its tension field $2b_p$ vanishes.
\end{proof}

\subsection{Convergence of re-centred chains}\label{sec:chains}
\emph{Choice of radii.} Let $R(p)\in(0,\infty]$ be the supremum of those $s$ for which the closed $d_G$-ball of radius $s$ about $p$ is compact. It is $\Gamma$-invariant, and either identically infinite or $1$-Lipschitz. Put $\delta(p)=\frac14\min\{1,R(p)\}$. By (M4) and Proposition~\ref{prop:equiv} we may shrink $r$, keeping it positive, continuous and $\Gamma$-invariant, so that $d_G(\chi_p(a),p)\le\delta(p)$ for $\abs a<r(p)$. We use such radii from now on.

Fix $\varepsilon>0$. From the current point $p$ choose a random vector $Z\in B_{r(p)}\subset\Hh_p$ and jump to $\chi_p(Z)$, with one of two laws:
\begin{enumerate}[label=(\Roman*)]
\item $Z=A^p_{\varepsilon\wedge\tau_p}$, where $A^p$ is Brownian motion of $\chi_p^*g_p$ started at $0$ and $\tau_p$ its exit time from $B_{r(p)/2}$;
\item $Z=\sqrt\varepsilon\,\xi\,\mathbf 1\{\sqrt\varepsilon\abs\xi<r(p)/2\}$, with $\xi$ uniform on the sphere of radius $\sqrt{2m}$ in $\Hh_p$.
\end{enumerate}
Both laws are natural in $(X_p,h_p)$, hence $\Gamma$-equivariant. Let $(Y^\varepsilon_n)_{n\ge0}$ be the resulting Markov chain.
\begin{theorem}\label{thm:conv}
Assume that $G$-Brownian motion $B$ on $\T$ started at $p_0=Y^\varepsilon_0$ is non-explosive. Then $Y^\varepsilon_{\lfloor t/\varepsilon\rfloor}\to B_t$ in law in $D([0,\infty),\T)$ as $\varepsilon\downarrow0$.
\end{theorem}
\begin{proof}
Let $f\in C_c^\infty(\T)$ with support $K$, set $Q_\varepsilon f(p)=\E f(\chi_p(Z))$, and let $K'=\{p: d_G(p,K)\le\delta(p)\}$. For $p\in K'$ and a nearest point $q\in K$ one has $d_G(p,q)\le\delta(p)\le\frac14R(p)\le\frac13R(q)$ by the Lipschitz property, so $K'$ is compact. If $p\notin K'$ then $Q_\varepsilon f(p)=0=f(p)$. It therefore suffices to show $(Q_\varepsilon f-f)/\varepsilon\to\frac12\Delta_Gf$ uniformly on $K'$. In case (I), Dynkin's formula gives
\[Q_\varepsilon f(p)-f(p)=\E\int_0^{\varepsilon\wedge\tau_p}\big(\tfrac12\Delta_{g_p}f\big)(\chi_p(A^p_s))\,ds.\]
The integrand is continuous in $(p,a)$ by (M4) and equals $\frac12\Delta_Gf(p)$ at $a=0$ by Theorem~\ref{thm:centred}; moreover $\P(\tau_p\le\varepsilon)\le Ce^{-c/\varepsilon}$ uniformly on compacta. In case (II) put $F=f\circ\chi_p$. Since $\E\xi=0$ and $\E[\xi\otimes\xi]=\mathrm{id}$, Taylor's formula gives $\E F(Z)-F(0)=\frac\varepsilon2\Delta_{\mathrm{flat}}F(0)+O(\varepsilon^{3/2})$, and Proposition~\ref{prop:gauge} applies.

Uniform convergence of the discrete generators on $C_c^\infty(\T)\oplus\R$, which is dense in the continuous functions on the one-point compactification $\widehat\T$, yields relative compactness in $D([0,\infty),\widehat\T)$, and every subsequential limit solves the martingale problem for $\frac12\Delta_G$ \cite[Ch.~3--4]{EthierKurtz}. A jump can meet a given compact set only if it starts in a compact set, so jumps vanish uniformly in the metric of $\widehat\T$ and limits have continuous paths. By localisation \cite[\S4.6]{EthierKurtz} and non-explosion of $B$, every limit coincides with $B$ in law.
\end{proof}

\subsection{Second-order consistency}
\begin{theorem}\label{thm:second}
Suppose Kuranishi coordinates at $p$ are normal for $G$, i.e.\ $\chi_p^*G=I+O(\abs a^2)$. Let $A$ and $Z$ be the Brownian motions of $\chi_p^*g_p$ and $\chi_p^*G$ started at $0$, driven by the same complex Brownian motion $W$ (with $\E\abs{W^k_t}^2=2t$), and $\tau$ the first exit time of either from a small ball $B_r$. Then for $t\le1$,
\[\E\sup_{s\le t\wedge\tau}\abs{A_s-Z_s}^2\le Ct^3.\]
\end{theorem}
\begin{proof}
In holomorphic coordinates the K\"ahler Laplacian has no first-order terms, so $dA=\sigma_1(A)\,dW$ and $dZ=\sigma_2(Z)\,dW$, where $\sigma_1,\sigma_2$ are Hermitian square roots of the inverse metric matrices (transposed according to the index convention). Both metrics are $I+O(\abs a^2)$, so $\norm{\sigma_1(x)-\sigma_2(x)}\le C\abs x^2$, and $\sigma_1$ is Lipschitz on $B_r$. By Doob's inequality,
\[u(t):=\E\sup_{s\le t\wedge\tau}\abs{A_s-Z_s}^2\le C\int_0^t\big(u(s)+\E\abs{Z_{s\wedge\tau}}^4\big)ds.\]
Since $\E\abs{Z_{s\wedge\tau}}^4\le Cs^2$, Gr\"onwall's lemma yields $u(t)\le Ct^3$.
\end{proof}

\section{Global theory: conservativity, recurrence, ergodicity}\label{sec:global}
\subsection{Metric domination}
\begin{theorem}\label{thm:dom}
Let $(M,\omega)$ be a connected K\"ahler manifold of complex dimension $m$ with $\omega\le C\omega_P$ for a complete Hermitian metric $\omega_P$ with $\vol_P(M)<\infty$. Then:
\begin{enumerate}
\item $\vol_\omega(M)<\infty$, and there are compactly supported Lipschitz functions $0\le\chi_R\le1$ with $\chi_R\to1$ pointwise and $\int_M\abs{d\chi_R}^2_\omega\,d\vol_\omega\to0$;
\item $H^1_0(M,\omega)=H^1(M,\omega)$, so $\frac12\Delta_\omega$ has a unique Markovian self-adjoint extension;
\item Brownian motion on $(M,\omega)$ is conservative and recurrent; $\pi=\vol_\omega/\vol_\omega(M)$ is its unique invariant probability and is reversible; $\norm{P_t(x,\cdot)-\pi}_{\mathrm{TV}}\to0$ for every $x$; and $T^{-1}\int_0^Tf(B_t)\,dt\to\int_Mf\,d\pi$ a.s.\ for every $f\in L^1(\pi)$ and every starting point.
\end{enumerate}
The same holds for orbifolds, working with invariant functions and metrics in local uniformisations.
\end{theorem}
\begin{proof}
(1) Inequalities between positive $(1,1)$-forms are preserved under wedge products, so $\omega^m\le C^m\omega_P^m$ and $\vol_\omega(M)\le C^m\vol_P(M)$. By completeness of $\omega_P$ there are cut-offs $\chi_R$ with $\abs{d\chi_R}_P\le c/R$. For any real Lipschitz $\chi$ and Hermitian form $\omega$,
\[\abs{d\chi}^2_\omega\,d\vol_\omega=2i\,\partial\chi\wedge\dbar\chi\wedge\frac{\omega^{m-1}}{(m-1)!}.\]
Since $i\,\partial\chi\wedge\dbar\chi\ge0$,
\[\int_M\abs{d\chi_R}^2_\omega\,d\vol_\omega\le C^{m-1}\int_M\abs{d\chi_R}^2_P\,d\vol_P\le C^{m-1}c^2\vol_P(M)/R^2\to0.\]
(2) Here $H^1=\{u\in L^2:du\in L^2\}$ and $H^1_0$ is the closure of $C_c^\infty$ in $H^1$. For bounded $f\in H^1(M,\omega)$, $\chi_Rf\to f$ in $H^1$ by (1) and dominated convergence; bounded functions are dense in $H^1$.
(3) By (1), $\chi_R\to1$ with Dirichlet energy tending to $0$. Hence the semigroup is recurrent, and therefore conservative \cite[\S1.6]{FOT}. Since $\vol_\omega(M)<\infty$, $\pi$ is invariant and reversible. The transition densities are smooth and positive on a connected manifold, complete or not, and the semigroup is conservative; this gives uniqueness, total variation convergence and the ergodic theorem for $\pi$-a.e.\ starting point. If $h(x)$ is the probability, starting from $x$, that the time averages converge to $\int f\,d\pi$, then $h=P_th$ and $h=1$ a.e.; since $P_t(x,\cdot)$ has a density, $h\equiv1$.
\end{proof}

\subsection{Polarised Calabi--Yau manifolds and curves}
\begin{theorem}\label{thm:cy}
Let $M'$ be a connected smooth quasi-projective variety carrying a family of polarised Calabi--Yau (or hyperk\"ahler) manifolds whose Kodaira--Spencer map is injective everywhere, and $G$ its Weil--Petersson metric. Then $G\le C\omega_P$ for a Poincar\'e-type metric $\omega_P$ on $M'$, so all conclusions of Theorem~\ref{thm:dom} hold.
\end{theorem}
\begin{proof}
By Hironaka \cite{Hironaka}, $M'=\overline M\setminus D$ with $\overline M$ smooth projective and $D$ a simple normal crossing divisor. There is a complete K\"ahler metric $\omega_P$ of finite volume on $M'$ which near $D$ is comparable to the product of Poincar\'e metrics on punctured discs and Euclidean metrics on discs \cite{CornalbaGriffiths,Zucker}. It suffices to bound $G$ by $\omega_P$ near $D$, on a shrunken $(\Delta^*)^k\times\Delta^{m-k}$. The period map lifts to $\H^k\times\Delta^{m-k}$ as a holomorphic horizontal map $P$ into the period domain, whose invariant Hermitian metric $h_D$ has holomorphic sectional curvature bounded above by a negative constant in horizontal directions \cite{GriffithsSchmid}. Using an extremal disc for the Kobayashi metric and the Ahlfors--Schwarz lemma \cite{Ahlfors38,Royden},
\[h_D(dPv,dPv)\le C\max_j\abs{v_j}^2_{\mathrm{Poin}}\le C'\abs v_P^2.\]
Finally $h_D(dPv,dPv)$ is the sum of the squared norms of all components $H^{q,n-q}\to H^{q-1,n-q+1}$ of $dPv$, and the component with $q=n$ has squared norm $G(v,v)$. Hence $G(v,v)\le C'\abs v_P^2$.
\end{proof}
\begin{proposition}\label{prop:curves}
The conclusions of Theorem~\ref{thm:dom} hold on the moduli orbifold $\M_g$, $g\ge2$, with the Weil--Petersson metric. Moreover $\norm{P_tf-\pi f}_{L^2(\pi)}\le e^{-\mu_1t/2}\norm{f-\pi f}_{L^2(\pi)}$, where $\mu_1>0$ is the first non-zero eigenvalue of $-\Delta_G$.
\end{proposition}
\begin{proof}
By Masur's asymptotics \cite{Masur}, near the Deligne--Mumford boundary the diagonal entries of $G$ in a plumbing parameter $t_j$ behave like $\abs{t_j}^{-2}(-\log\abs{t_j})^{-3}$, and are bounded in the remaining directions. A positive Hermitian matrix is bounded by $m$ times its diagonal, so $G$ is dominated by an orbifold Poincar\'e metric. Apply Theorem~\ref{thm:dom}. The spectrum of $-\Delta_G$ is discrete \cite{JMMV}, and by Theorem~\ref{thm:dom}(2) our self-adjoint realisation agrees with the one studied there; connectedness gives $\mu_1>0$.
\end{proof}
\begin{corollary}[Brownian motion of complex structures]\label{cor:bm}
Suppose $\Gamma$ has a torsion-free subgroup $\Gamma'$ of finite index such that $M'=\Gamma'\backslash\T$ satisfies the hypothesis of Theorem~\ref{thm:dom}. Then the image $[X_{B_t}]$ in $\M=\Gamma\backslash\T$ of $G$-Brownian motion is a diffusion which (i) is the limit of re-centred Kuranishi diffusions, (ii) does not depend on $\Gamma'$, the marking, the base chart or the holomorphic gauge, (iii) exists for all time, and (iv) is ergodic with respect to normalised Weil--Petersson volume.
\end{corollary}
\begin{proof}
Conservativity on $M'$ (Theorem~\ref{thm:dom}) lifts to the covering $\T$, so Theorem~\ref{thm:conv} applies. The law of $B$ is $\Gamma$-equivariant, so its image in $\M$ is a Markov process defined without reference to $\Gamma'$ or the marking. The limit generator is $\frac12\Delta_G$ (Theorem~\ref{thm:centred}, Proposition~\ref{prop:equiv}). An invariant set in $\M$ pulls back to an invariant set in $M'$, which gives ergodicity.
\end{proof}
\begin{remark}
For $\mathsf{Sp}(2g,\Z)\backslash\H_g$, which is complete and of finite volume \cite{BHC}, Theorem~\ref{thm:dom} applies directly with $\omega_P=\omega$.
\end{remark}

\section{Global lifts}\label{sec:lifts}
\begin{proposition}\label{prop:mart}
If $F:\T\to E$ is a holomorphic map into a separable complex Hilbert space, then $F(B_t)$ is a conformal local martingale up to the lifetime of $B$: for all $\psi\in E$, $Z=\ip{F(B)}\psi$ is a local martingale with $\ip ZZ=0$.
\end{proposition}
\begin{proof}
Since $F$ is holomorphic and $G$ K\"ahler, $\Delta_GF=0$. Moreover $d\ip ZZ$ is the complex-bilinear pairing of $\partial Z$ with itself, which vanishes on $(1,0)$-forms.
\end{proof}
\begin{theorem}[Convergence in Teichm\"uller space]
Let $\beta:\T_g\to\C^{3g-3}$ be a Bers embedding, $g\ge2$, and $B$ Weil--Petersson Brownian motion on $\T_g$. Then $\beta(B_t)$ is a bounded conformal martingale, converges a.s., and its limit lies in $\partial\beta(\T_g)$. In particular $B$ is transient on $\T_g$ while its image in $\M_g$ is recurrent.
\end{theorem}
\begin{proof}
$B$ is non-explosive because its projection to $\M_g$ is (Proposition~\ref{prop:curves}). The image of $\beta$ is bounded \cite{ImayoshiTaniguchi}, so Proposition~\ref{prop:mart} and martingale convergence give $\beta(B_t)\to\beta_\infty$ a.s. If $\beta_\infty\in\beta(\T_g)$ with positive probability, then on that event $B_t$ converges in $\T_g$ and its projection converges in $\M_g$, contradicting recurrence and ergodicity (Theorem~\ref{thm:dom}(3)).
\end{proof}

\subsection{A flat global lift for elliptic curves}
On the upper half-plane $\H$ of marked elliptic curves $G=\abs{d\tau}^2/(4(\operatorname{Im}\tau)^2)$. In the Kuranishi coordinate $a=(\tau_0-\tau)/(\tau-\bar\tau_0)$ at $\tau_0$ we have $G=\abs{da}^2/(1-\abs a^2)^2$ on $\D$, while $g_{\tau_0}=\abs{da}^2$. Define
\[\Psi(a)=\Big(a,\frac{a^2}{\sqrt2},\frac{a^3}{\sqrt3},\dots\Big)\in\ell^2.\]
\begin{theorem}\label{thm:ell}\leavevmode
\begin{enumerate}
\item $\Psi$ is a holomorphic isometric immersion of $(\H,G)$ into $\ell^2$.
\item There is an affine isometric action $v\mapsto U_\gamma v+b_\gamma$ of $\mathsf{SU}(1,1)\cong\SL(2,\R)$ on $\ell^2$ with $\Psi(\gamma a)=U_\gamma\Psi(a)+b_\gamma$, where $b_\gamma=\Psi(\gamma0)$ and $\norm{b_\gamma}^2=-\log(1-\abs{\gamma0}^2)$.
\item If $B$ is $G$-Brownian motion started at $a=0$, then $\Psi(B_t)$ is an $\ell^2$-valued conformal martingale with $\E\norm{\Psi(B_t)}^2=2t$.
\end{enumerate}
\end{theorem}
\begin{proof}
(1) $\norm{d\Psi}^2=\sum_{n\ge1}n\abs a^{2(n-1)}\abs{da}^2=\abs{da}^2/(1-\abs a^2)^2$.
(2) Let $K(a,b)=\ip{\Psi(a)}{\Psi(b)}=-\log(1-a\bar b)$. For $\gamma a=(\alpha a+\beta)/(\bar\beta a+\bar\alpha)$ with $\abs\alpha^2-\abs\beta^2=1$,
\[1-\gamma a\,\overline{\gamma b}=\frac{1-a\bar b}{(\bar\beta a+\bar\alpha)\overline{(\bar\beta b+\bar\alpha)}},\]
so $K(\gamma a,\gamma b)=K(a,b)+k(a)+\overline{k(b)}$ for a holomorphic $k$. Hence $\ip{\Psi(\gamma a)-\Psi(\gamma0)}{\Psi(\gamma b)-\Psi(\gamma0)}=K(a,b)$. Since the $\Psi(a)$ span a dense subspace, $\Psi(a)\mapsto\Psi(\gamma a)-\Psi(\gamma0)$ extends to a unitary $U_\gamma$. Applying the definition twice gives $U_{\gamma\gamma'}=U_\gamma U_{\gamma'}$ and $b_{\gamma\gamma'}=U_\gamma b_{\gamma'}+b_\gamma$.
(3) $\Psi(B)$ is a conformal local martingale by Proposition~\ref{prop:mart}. Since $\Delta_G=(1-\abs a^2)^2\Delta_{\mathrm{flat}}$ and $\norm{\Psi(a)}^2=-\log(1-\abs a^2)$, one finds $\Delta_G\norm\Psi^2=4$. With $\tau_r$ the exit time from $\abs a<r$, $\E\norm{\Psi(B_{t\wedge\tau_r})}^2=2\E(t\wedge\tau_r)\le2t$. Doob's inequality and monotone convergence in $r$ give $\E\sup_{s\le t}\norm{\Psi(B_s)}^2\le8t$, so $\Psi(B)$ is a true martingale, and dominated convergence gives $\E\norm{\Psi(B_t)}^2=2t$.
\end{proof}

\subsection{No invariant lifts}
\begin{theorem}
Let $\Gamma'\subset\Gamma$ have finite index, with $M'=\Gamma'\backslash\T$ satisfying the hypothesis of Theorem~\ref{thm:dom} and $m\ge1$. There is no $\Gamma'$-invariant holomorphic isometric immersion $\Psi$ of $(\T,G)$ into a Hilbert space.
\end{theorem}
\begin{proof}
For a unit vector $e$, $F=\ip\Psi e$ descends to a holomorphic function on $M'$ with $\abs{dF}$ bounded, hence of finite Dirichlet energy. Let $u=\operatorname{Re}F$ and $u_N=(-N)\vee(u\wedge N)$. By Theorem~\ref{thm:dom}(2), $u_N\in H^1_0(M')$, so by harmonicity $\int_{M'}\ip{\nabla u}{\nabla u_N}=0$, i.e.\ $\int_{\{\abs u<N\}}\abs{\nabla u}^2=0$ for all $N$. Hence $u$, and similarly $\operatorname{Im}F$, is constant, so $d\Psi=0$, contradicting isometry.
\end{proof}

\section{Without polarisation: no equivariant diffusion}\label{sec:unpol}
Complex structures on $\R^{2n}$ compatible with the standard orientation form $J_n=\SL(2n,\R)/K$, where $K=\{A\in\mathsf{GL}(n,\C):\abs{\det A}^2=1\}\supset\SL(n,\C)$. The group $\SL(2n,\Z)$ acts on $J_n$.
\begin{theorem}
Let $n\ge2$ and $\Gamma\subset\SL(2n,\Z)$ of finite index. There is no $\Gamma$-invariant measurable field $Q$ on $J_n$ of symmetric $2$-tensors with $Q_p$ positive definite for almost every $p$.
\end{theorem}
\begin{proof}
Let $\mathfrak m\cong M_n(\C)$ be the tangent space at the base point, consisting of antilinear endomorphisms, on which $k\in K$ acts by $a\mapsto ka\bar k^{-1}$. Pulling $Q$ back to $\SL(2n,\R)$ gives a measurable map $F$ into positive definite forms on $\mathfrak m^*$ with $F(\gamma x)=F(x)$ and $F(xk)=k^{-1}\cdot F(x)$, hence a map on $\Gamma\backslash\SL(2n,\R)$, which has finite Haar measure \cite{BHC}. Take a non-trivial unipotent $u\in\SL(n,\C)$, such as $I+E_{12}$, and a set $S$ of positive measure on which $F$ takes values in a compact set of positive definite forms. By Poincar\'e recurrence for right translation by $u$, for a.e.\ $x\in S$ there are $n_j\to\infty$ with $xu^{n_j}\in S$. Thus $u^{-n_j}\cdot F(x)=F(xu^{n_j})$ stays in a compact set. But $u$ acts on $\mathfrak m^*$ by a non-trivial unipotent map, whose powers are unbounded on some vector, so $u^{-n}\cdot F(x)$ leaves every compact set of positive definite forms: a contradiction.
\end{proof}

\section{Examples and summary}
\subsection{The modular orbifold $\M_{1,1}$}
Here $\T=\H$, $\Gamma=\SL(2,\Z)$, and the canonical generator is $L=\frac12\Delta_G=2y^2(\partial_x^2+\partial_y^2)$ with $\tau=x+iy$, so $d\tau_t=2y_t\,dW_t$ with $W$ a standard complex Brownian motion.
\begin{proposition}
(1) The invariant probability is $\frac3\pi y^{-2}dx\,dy$ on the standard fundamental domain, and the $L^2$ spectral gap of $-L$ is $\frac12$. (2) On $\H$, a.s.\ $y_t\to0$ and $\tau_t\to\tau_\infty\in\R$, where $\tau_\infty$ has the Cauchy law with centre $x_0$ and scale $y_0$; in the coordinate $a$ based at $\tau_0$ the limit is uniform on $\partial\D$. (3) $j(\tau_t)$ is a planar Brownian motion run with the diverging clock $\int_0^t4y_s^2\abs{j'(\tau_s)}^2ds$.
\end{proposition}
\begin{proof}
(1) The measure is the normalised $G$-volume. Here $-L$ is twice the hyperbolic Laplacian, whose spectrum on the modular surface consists of $0$, the interval $[\frac14,\infty)$ and eigenvalues above $\frac14$ \cite{Iwaniec}. (2) $\tau_t$ is a time change of planar Brownian motion started at $x_0+iy_0$ and stopped on leaving $\H$; its exit law is the Poisson kernel. (3) Since $j$ is holomorphic, $j(\tau_t)$ is a time-changed planar Brownian motion with the stated clock. A finite total clock would make $j(\tau_t)$ converge, contradicting recurrence on $\M_{1,1}$ (Theorem~\ref{thm:dom}).
\end{proof}
\subsection{Summary table}
\begin{center}\small
\setlength{\tabcolsep}{4pt}
\begin{tabular}{@{}lllll@{}}
\toprule
Moduli & $g_p$ & Weil--Petersson $G$ & Global diffusion & Flat lift of $G$\\
\midrule
Elliptic curves & flat & hyperbolic, complete & ergodic, gap $\frac12$ & twisted, global\\
Curves, $g\ge2$ & flat & incomplete & ergodic, exp.\ rate & open\\
Abelian, $g\ge2$ & flat & symmetric, complete & ergodic & none, even locally\\
Polarised K3 & K\"ahler & incomplete at walls & ergodic & none, even locally\\
Calabi--Yau 3-folds & K\"ahler & often incomplete & ergodic & open\\
Unpolarised tori, $n\ge2$ & flat & --- & none equivariant & ---\\
\bottomrule
\end{tabular}
\end{center}

\section{Limitations and open problems}
The canonicity in Theorem B is relative to computing the diffusion at $p$ in the chart based at $p$ with a canonical metric on $X_p$. We assume the global existence of $(\T,\Gamma)$ and unobstructedness; obstructed or singular moduli spaces remain open. Key open problems include:
\begin{enumerate}[label=(\roman*)]
\item Does the Weil--Petersson metric of $\T_g$, $g\ge2$, admit a local holomorphic isometric immersion into a Hilbert space?
\item Does there exist a Calabi--Yau threefold, not of locally symmetric type, satisfying $\norm{\frac12(a\wedge a)\intp\Omega}^2=\frac12\norm a^4$, or even $g_p=G$?
\item Is the spectrum of $-\Delta_G$ discrete on Calabi--Yau moduli with finite-distance boundary, as on $\M_g$ \cite{JMMV}?
\item Quantify the convergence rate in Theorem~\ref{thm:conv} (Theorem~\ref{thm:second} suggests first-order weak error in $\varepsilon$ on compacta).
\item Extend the re-centring construction across singular points of obstructed moduli spaces.
\item Describe the exit boundary of $\T$ for Calabi--Yau moduli, in analogy with the Teichm\"uller case.
\end{enumerate}

\section*{Declarations}
\noindent\textbf{Use of generative AI tools.} AI-based tools were used to draft and polish this manuscript, including formatting, cross-references and exposition. In addition, Claude (Anthropic) was used to check the mathematics, to propose corrections and additional proof details (which are included in this version), and to check and complete the bibliography. OpenAI Codex was used for a further automated review of an earlier draft. AI tools are not authors. The author has reviewed all statements, proofs and references and takes full responsibility for the content, correctness and originality of the paper.

\medskip
\noindent\textbf{Funding, conflicts of interest, data availability.} No external funding is associated with this manuscript. The author declares no competing interests. No datasets were generated or analysed.

\end{document}